\documentclass[12pt]{amsart}
\usepackage{amssymb}
\usepackage{url}
\usepackage{hyperref}
\allowdisplaybreaks

\hypersetup{
  colorlinks=true,
  linkcolor=blue,
  citecolor=blue,
  urlcolor=blue,
  pdftitle={Two endpoints of an alternating sum},
  pdfauthor={Su Hu and Min-Soo Kim}
}

\newcommand{\Z}{\mathbb{Z}}
\newcommand{\Q}{\mathbb{Q}}
\newcommand{\Zp}{\mathbb{Z}_p}
\newcommand{\Qp}{\mathbb{Q}_p}
\newcommand{\Lam}{\Lambda}
\newcommand{\dd}{\mathrm{d}}
\newcommand{\sh}{\tau}

\newtheorem{theorem}{Theorem}[section]
\newtheorem{lemma}[theorem]{Lemma}

\theoremstyle{definition}
\newtheorem{remark}[theorem]{Remark}

\numberwithin{equation}{section}
\newcommand{\abs}[1]{\lvert#1\rvert}

\begin{document}

\title{Two endpoints of an alternating sum}

\author{Su Hu}
\address{Department of Mathematics, South China University of Technology,
Guangzhou, Guangdong 510640, China}
\email{mahusu@scut.edu.cn}

\author{Min-Soo Kim}
\address{Department of Mathematics Education, Kyungnam University,
Changwon, Gyeongnam 51767, Republic of Korea}
\email{mskim@kyungnam.ac.kr}


\begin{abstract}
What value should one assign to the divergent series
$0-1+2-3+\cdots$? Damping the terms gives $-1/4$. Adding the terms in the
usual way, stopping at lengths $3$, $9$, $27,\dots$, and measuring
closeness $3$-adically gives an answer exactly twice as large. The two
answers are not rival theories of summation. Both come from one old
finite identity of Euler: an alternating sum of polynomial values
collapses to its first and last terms. Damping keeps only the first
endpoint; the $3$-adic limit, by changing what ``small'' means, brings
the last endpoint back. The same identity explains several classical
formulas for Euler and Bernoulli polynomials. The arguments use only
polynomial algebra and a change in how closeness to zero is measured.
\end{abstract}

\maketitle

\section{Introduction}\label{sec:intro}

What value should we assign to $0-1+2-3+\cdots$? One answer is to damp
the terms before adding them. Differentiating the geometric series gives
\[
\sum_{k\ge0}(-1)^{k}kz^{k}=-\frac{z}{(1+z)^{2}}\qquad(0<z<1).
\]
Letting $z$ increase to $1$ gives the Abel sum, $-1/4$. Another answer
starts with ordinary partial sums. For odd $m$ there are $(m-1)/2$ pairs
after the initial zero, each contributing $1$:
\[
0+(-1+2)+\cdots+\bigl(-(m-2)+(m-1)\bigr)=\frac{m-1}{2}.
\]
At lengths $m=3,9,27$ these sums are $1,4,13$, and $2\cdot1+1$,
$2\cdot4+1$, $2\cdot13+1$ are exactly $3,9,27$. The partial sums do not
merely grow: twice each sum differs from $-1$ by an increasingly high
power of $3$. Thus the sums approach $-1/2$ in the $3$-adic metric. Why
does this procedure give twice the Abel sum? Does replacing $k$ by $k^{2}$
or $k^{3}$ preserve the factor of two?

The two procedures are not rival theories of summation. Both are readings
of one finite identity, in which an alternating sum collapses to its
first and last terms. The identity itself goes back to Euler; our subject
is what the two readings explain. Damping keeps one endpoint. Letting the
lengths tend to zero $p$-adically brings the other endpoint back, with a
sign determined by parity. The same inversion of the averaging operator
yields the reflection formula for Euler polynomials and
parity-restricted binomial identities for Euler and Bernoulli
polynomials. In each application, the same sign controls the parity
restriction.

\section{The polynomial that undoes an average}\label{sec:id}

Let $f\in\Q[x]$. We seek a polynomial $g$ satisfying
\begin{equation}\label{av}
g(x)+g(x+1)=2f(x).
\end{equation}
There is exactly one. Indeed, the averaging operator
\[
(Ah)(x)=\frac{h(x)+h(x+1)}{2}
\]
preserves both degree and leading coefficient. It is therefore
unitriangular in the monomial basis, and hence invertible, so
$g=A^{-1}f$ is the unique solution. Equivalently, the coefficients of
$g$ can be determined from highest to lowest. Since
$A=I+\tfrac12N$, where $N$ maps $\Z[x]$ into itself and lowers degrees,
$A^{-1}=\sum_{k\ge0}(-\tfrac12N)^{k}$ is a finite sum on each polynomial;
in particular, if $f\in\Z[x]$, then the denominators of $g$ are powers of
$2$. For $f(x)=x$ the answer is $g(x)=x-\frac12$; for $f(x)=x^{3}$ the
same recursion produces
\[
g(x)=x^{3}-\tfrac32x^{2}+\tfrac14,
\]
as one checks by adding $g(x+1)$. For $f(x)=x^{r}$ the solutions are the
Euler polynomials $E_{r}$, defined by
\[
\frac{2e^{xt}}{1+e^{t}}
=\sum_{r\ge0}E_{r}(x)\frac{t^{r}}{r!}.
\]
Averaging this generating function at $x$ and at $x+1$ gives $e^{xt}$, so
$E_{r}(x)+E_{r}(x+1)=2x^{r}$.

Write $\Lam(f)=g(0)=(A^{-1}f)(0)$. Then
$\Lam\bigl((x+a)^{r}\bigr)=E_{r}(a)$, because $A^{-1}$ commutes with
translation. Applying a linear functional to a polynomial instead of
substituting a number is a device of classical umbral calculus; Gessel
\cite[Section~7]{Gessel} develops the Bernoulli form of it. Here the
functional is visible in a finite sum. Let
\[
S_{m}(f)=\sum_{k=0}^{m-1}(-1)^{k}f(k).
\]

\begin{lemma}\label{main}
For every $m\ge1$,
\begin{equation}\label{collapse}
2S_{m}(f)=\Lam(f)+(-1)^{m-1}g(m).
\end{equation}
\end{lemma}

\begin{proof}
Substitute \eqref{av} term by term:
\[
2S_{m}(f)=\sum_{k=0}^{m-1}(-1)^{k}\bigl(g(k)+g(k+1)\bigr).
\]
Every interior value $g(k)$, $1\le k\le m-1$, occurs twice, once with each
sign, and cancels. What remains is $g(0)+(-1)^{m-1}g(m)$.
\end{proof}

\begin{remark}[The two branches]\label{branches}
For odd $m$ the far endpoint enters with a plus sign; for even $m$ it
enters with a minus sign. Thus the two signs give two polynomial
expressions for $2S_{m}(f)$. At $m=0$, the even expression gives
$0=2S_{0}(f)$, whereas the odd expression, interpreted by polynomial
continuation rather than as an empty sum, gives $2\Lam(f)$. The sums
$S_{m}(f)$ therefore lie on two different polynomials in $m$, which
differ only in the sign of the second endpoint. Every question below
concerns which of the two branches is being read.
\end{remark}

\begin{remark}[Attribution]\label{attrib}
For $f(x)=x^{r}$, Lemma~\ref{main} is Euler's alternating power-sum
formula, a finite form of Euler summation; see \cite[Section~23.1]{AS}
for the polynomial version, \cite[Chapter~VIII]{Hardy} for Euler's
summation method, and \cite{Euler} for the original. Neither the
recursion \eqref{av} nor Lemma~\ref{main} is new. Our emphasis is on
what the two endpoint terms explain.
\end{remark}

The constants $E_{r}(0)$ come out of the same recursion without a
generating function. Since $A$ commutes with translation, so does
$A^{-1}$, and evaluating $A(A^{-1}f)=f$ at $0$ gives
$\Lam\bigl(f(x+1)\bigr)+\Lam(f)=2f(0)$. For $f(x)=x^{r}$
this reads
\[
2E_{r}(0)=2\cdot0^{r}-\sum_{j=0}^{r-1}\binom{r}{j}E_{j}(0)
\qquad(0^{0}=1),
\]
so the values are determined row by row. The first few are
\[
\begin{array}{c|rrrrrrr}
r&0&1&2&3&4&5&6\\ \hline
E_{r}(0)&1&-\tfrac12&0&\tfrac14&0&-\tfrac12&0
\end{array}
\]
and induction on $r$ gives $2^{r}E_{r}(0)\in\Z$.

\section{Abel summation keeps one endpoint}\label{sec:abel}

For a polynomial $h$ put
\[
F_{h}(z)=\sum_{k\ge0}(-1)^{k}h(k)z^{k}\qquad(0<z<1).
\]
On a monomial $h(x)=x^{r}$ this is
$\bigl(z\frac{\dd}{\dd z}\bigr)^{r}\frac{1}{1+z}$, a rational function
whose only pole is at $z=-1$; hence $F_{h}$ extends continuously to
$z=1$. Its value there is the Abel sum of $\sum_{k\ge0}(-1)^{k}h(k)$.
Shift the index in the series for $g$, using $0<z<1$:
\begin{align*}
\sum_{k\ge0}(-1)^{k}g(k+1)z^{k+1}
&=-\sum_{j\ge1}(-1)^{j}g(j)z^{j}\\
&=g(0)-\sum_{j\ge0}(-1)^{j}g(j)z^{j}=g(0)-F_{g}(z).
\end{align*}
Multiply \eqref{av}, in the form $2f(k)=g(k)+g(k+1)$, by
$(-1)^{k}z^{k+1}$ and sum:
\begin{equation}\label{abel}
2zF_{f}(z)=zF_{g}(z)+g(0)-F_{g}(z).
\end{equation}
Both sides are regular at $z=1$, and there the two copies of $F_{g}$
cancel, leaving
\begin{equation}\label{half}
\text{Abel sum of }\sum_{k\ge0}(-1)^{k}f(k)=\tfrac12\Lam(f).
\end{equation}
For $f(x)=x$ this is $-1/4$; for $f(x)=x^{3}$ it is $1/8$.

The tail has the same shape. For odd $m$,
\[
\sum_{k\ge m}(-1)^{k}f(k)z^{k}
=-z^{m}\sum_{j\ge0}(-1)^{j}f(j+m)z^{j}.
\]
The inner series is the damped series of the translated polynomial
$f(x+m)$, whose companion under \eqref{av} is $g(x+m)$; its Abel sum is
$g(m)/2$, so the tail has Abel sum $-g(m)/2$. Taking Abel sums and
subtracting the tail from the whole series recovers \eqref{collapse} for
odd $m$: the finite sum is the difference of two Abel sums. In the Abel
reading, the far endpoint is pushed out of reach, and only $g(0)/2$
remains.

\section{The \texorpdfstring{$p$}{p}-adic reading returns the other endpoint}
\label{sec:padic}

Let $p$ be prime. In the $p$-adic metric, $\abs{p^{N}}_{p}=p^{-N}$, so
$p^{N}$ approaches $0$ rather than infinity. Polynomials are continuous
for this metric, and hence $g(p^{N})$ approaches $g(0)$.

\begin{theorem}\label{mainthm}
Let $f\in\Q[x]$ and let $m_{j}$ be positive integers with $m_{j}\to0$ in
$\Qp$. If every $m_{j}$ is odd, then $S_{m_{j}}(f)\to\Lam(f)$. If every
$m_{j}$ is even, then $S_{m_{j}}(f)\to0$.
\end{theorem}

\begin{proof}
By Lemma~\ref{main}, $2S_{m_{j}}(f)=\Lam(f)\pm g(m_{j})$, with the plus
sign for odd $m_{j}$ and the minus sign for even ones. Since
$g(m_{j})\to g(0)=\Lam(f)$, dividing by $2$ gives the stated limits.
\end{proof}

For odd $p$ the sequence $m=p^{N}$ is odd, so
$S_{p^{N}}(f)\to\Lam(f)$ in $\Qp$. The prime does not occur in the
answer: every odd prime produces the same rational number. Taking
$m=p^{N}$ brings the second endpoint back to zero, where it contributes a
second copy of $g(0)$; this accounts for the factor of two. On
polynomials, the limit just obtained is the fermionic $p$-adic integral
of Kim \cite{Kim}, and Hu and Kim \cite{HK} take that integral as their
starting point for a large family of Euler identities. The argument here is self-contained and uses only the finite identity above.

\begin{remark}[Parity and convergence]\label{even}
For even $m$ the far endpoint enters with a minus sign. In particular,
lengths $m=2^{N}$ give
$S_{2^{N}}(f)\to\frac12\bigl(g(0)-g(0)\bigr)=0$ in $\Q_{2}$ for every
$f$. More generally, let $m_{j}$ be positive integers tending to $0$ in
$\Qp$. If $\Lam(f)=0$, the odd and even branches both have limit $0$, so
no parity restriction is needed. If $\Lam(f)\ne0$, the full limit exists
exactly when the parity of $m_{j}$ is eventually constant, because odd
and even subsequences have the different limits $\Lam(f)$ and $0$. When
$p=2$, every integer sequence tending to $0$ is eventually even, so the
only possible limit is $0$.
\end{remark}

The three readings of \eqref{collapse} can therefore be tabulated by what
they do with the far endpoint. For the Abel entry, we first fix $0<z<1$
and let $m\to\infty$, so that the damped tail tends to $0$, and then let
$z\to1^{-}$; this differs from the finite-$m$ Abel tail computed in
Section~\ref{sec:abel}, which is nonzero.
\[
\begin{array}{l|c|c}
\text{reading} & \text{contribution of }g(m) & \text{value}\\ \hline
\text{Abel }(m\to\infty) & 0\ \text{(out of reach)} & \tfrac12\Lam(f)\\
p\text{-adic},\ m\ \text{odd} & +g(0) & \Lam(f)\\
p\text{-adic},\ m\ \text{even} & -g(0) & 0
\end{array}
\]
The Abel value is the average of the two $p$-adic values. The factor of
two is not a coincidence of two summation methods; it is the difference
between one endpoint and two.

How many digits does one finite sum give? Now suppose that $p$ is odd and
$f\in\Z[x]$. By Section~\ref{sec:id}, there is an integer $s\ge0$ for
which $2^{s}g\in\Z[x]$. For this integral polynomial,
$2^{s}\bigl(g(p^{N})-g(0)\bigr)$ is an integer divisible by $p^{N}$.
Consequently, $g(p^{N})-g(0)\in p^{N}\Z[1/2]$, where $\Z[1/2]$ is the
ring of rationals whose denominators are powers of $2$. Since $p^{N}$ is
odd and $2$ is invertible in $\Z[1/2]$, \eqref{collapse} gives
\begin{equation}\label{digits}
S_{p^{N}}(f)\equiv\Lam(f)\pmod{p^{N}}\qquad\text{in }\Z[1/2],
\end{equation}
where congruence means that the difference lies in $p^{N}\Z[1/2]$.
Equivalently, $2^{s}S_{p^{N}}(f)\equiv2^{s}\Lam(f)\pmod{p^{N}}$ in $\Z$.
For $f(x)=x^{3}$, $p=3$, and $N=2$, the nine-term sum is
$0-1+8-27+64-125+216-343+512=304\equiv7\pmod 9$. Since
$4\cdot7=28\equiv1\pmod9$, the residue $7$ represents $E_{3}(0)=1/4$
modulo $9$. Indeed, the $3$-adic expansion
$1/4=1+2\cdot3+0\cdot3^{2}+2\cdot3^{3}+0\cdot3^{4}+2\cdot3^{5}+\cdots$
begins with the digits $1,2$, and $7=1+2\cdot3$ records exactly those
first two digits.

\section{Reversal and the reflection law}\label{sec:rev}

Reversing the order of summation gives
\[
S_{m}(f)=(-1)^{m-1}S_{m}\bigl(f(m-1-x)\bigr).
\]
For the averaging equation \eqref{av}, the corresponding reflection is
$x\mapsto-1-x$.

\begin{lemma}\label{reflection}
$\Lam\bigl(f(-1-x)\bigr)=\Lam(f)$.
\end{lemma}

\begin{proof}
The companion of $x\mapsto f(-1-x)$ under \eqref{av} is
$x\mapsto g(-x)$, because $g(-x)+g(-x-1)=2f(-1-x)$. Evaluating the
companion at $0$ gives $g(0)=\Lam(f)$.
\end{proof}

Replacing $f(x)$ by $f(x+1)$ turns Lemma~\ref{reflection} into
\begin{equation}\label{refl}
\Lam\bigl(f(-x)\bigr)=\Lam\bigl(f(x+1)\bigr),
\end{equation}
and combining \eqref{refl} with
$\Lam\bigl(f(x+1)\bigr)+\Lam(f)=2f(0)$ gives the symmetric form
\begin{equation}\label{sym}
\Lam(f)+\Lam\bigl(f(-x)\bigr)=2f(0).
\end{equation}
Thus $\Lam(h)=h(0)$ for every even polynomial $h$; only the odd part of
$f$ carries information beyond $f(0)$. Applying
Lemma~\ref{reflection} to $f(x)=(x+a)^{r}$ gives
$E_{r}(a)=(-1)^{r}E_{r}(1-a)$, and hence
\begin{equation}\label{eulerefl}
E_{r}(1-a)=(-1)^{r}E_{r}(a),
\end{equation}
the reflection formula for Euler polynomials. At $a=1/2$ it gives
$E_{r}(1/2)=0$ for every odd $r$.

\section{One polynomial, two maps}\label{sec:two}

Averaging and differencing separate the two parity classes in the
expansions below. Let $\sh$ be the shift, $\sh h(x)=h(x+1)$, so that
\begin{equation}\label{ops}
A=\frac{I+\sh}{2},\qquad \Delta=\sh-I.
\end{equation}
Fix $a$, and let $\varepsilon_{a}$ and $\beta_{a}$ be the linear
functionals on $\Q[x]$ determined by $\varepsilon_{a}(x^{r})=E_{r}(a)$
and $\beta_{a}(x^{r})=B_{r}(a)$, where $B_{r}$ are the Bernoulli
polynomials. Since $A^{-1}x^{r}=E_{r}(x)$, we have
$\varepsilon_{a}(h)=(A^{-1}h)(a)$; in particular $\varepsilon_{0}=\Lam$.
Then
\begin{equation}\label{intertwine}
\varepsilon_{a}(Ah)=h(a),\qquad \beta_{a}(\Delta v)=v'(a),
\end{equation}
the first by the definition of $A^{-1}$, the second because, by the
addition formula $B_{r}(x+1)=\sum_{j}\binom{r}{j}B_{j}(x)$, the functional
$\beta_{a}$ sends $(x+1)^{r}-x^{r}$ to $B_{r}(a+1)-B_{r}(a)=ra^{r-1}$.
Thus $\varepsilon_{a}$ turns averaging into evaluation at $a$, and
$\beta_{a}$ turns differencing into differentiation at $a$.

Now take $u(x)=x^{n}(x-1)^{n}$ with $n\ge1$. Its shift is
$u(x+1)=x^{n}(x+1)^{n}$, and the binomial theorem gives
\[
u(x+1)=\sum_{i=0}^{n}\binom{n}{i}x^{n+i},\qquad
u(x)=\sum_{i=0}^{n}(-1)^{n+i}\binom{n}{i}x^{n+i},
\]
so the coefficient of $x^{n+i}$ in $Au$ is $\binom{n}{i}$ when $n+i$ is
even and is zero otherwise. Applying $\varepsilon_{a}$ and using
\eqref{intertwine}, we obtain
\begin{equation}\label{product}
\sum_{\substack{0\le i\le n\\ n+i\ \text{even}}}
\binom{n}{i}E_{n+i}(a)=a^{n}(a-1)^{n}.
\end{equation}
The case $n=2$ is $E_{2}(a)+E_{4}(a)=a^{2}(a-1)^{2}$. This can be
verified by expanding the left-hand side, but the derivation explains why
the square appears. What became of the discarded terms? Subtraction,
instead of addition, recovers them: $\Delta u=u(x+1)-u(x)$ is twice the
sum of the terms $\binom{n}{i}x^{n+i}$ with $n+i$ odd, so
\eqref{intertwine} gives
\begin{equation}\label{bern}
\sum_{\substack{0\le i\le n\\ n+i\ \text{odd}}}
\binom{n}{i}B_{n+i}(a)=\frac12\frac{\dd}{\dd a}\bigl(a^{n}(a-1)^{n}\bigr).
\end{equation}
At $n=2$ the surviving term on the left is $2B_{3}(a)$, and
$2B_{3}(a)=a(a-1)(2a-1)$ is half the derivative of the same square. One
polynomial accounts for both halves: its average returns it under the
Euler map, and its difference returns its derivative under the Bernoulli
map.

\begin{remark}[Attribution]
Identity \eqref{product} is the case $k=0$ of Theorem~1.12 of Hu and Kim
\cite{HK}, and \eqref{bern} is the case $\nu=0$ of Theorem~1 of Alzer and
Kwong \cite{AK}. The derivations above add no new identity; instead,
they explain the parity restriction. Averaging retains the terms for
which $u(x+1)$ and $u(x)$ have the same coefficient sign, whereas
differencing retains those for which the signs differ.
\end{remark}

\section*{Declaration of generative AI use}
During the preparation of this manuscript, the authors used generative
artificial intelligence tools to assist with the exposition and language of
the text, and with language editing, LaTeX checks, and checks of mathematical
consistency. The authors reviewed and edited all resulting output, verified
the originality and accuracy of the content, including all references, and
take full responsibility for the integrity of the entire manuscript. The
authors have checked the applicable terms of use of these tools and their
suitability for publication.

\end{document}